\documentclass[11pt]{article}
\usepackage[a4paper,margin=2.6cm]{geometry}
\usepackage{amsmath,amssymb,amsthm,mathtools}
\usepackage{xcolor}
\usepackage{graphicx,booktabs,multirow}
\usepackage[font=small,labelfont=bf]{caption}
\usepackage[colorlinks=true,linkcolor=blue!50!black,citecolor=green!40!black,urlcolor=blue!50!black]{hyperref}
\newtheorem{theorem}{Theorem}
\newtheorem{proposition}[theorem]{Proposition}
\newtheorem{corollary}[theorem]{Corollary}
\theoremstyle{remark}
\newtheorem{remark}[theorem]{Remark}
\theoremstyle{definition}

\newcommand{\R}{\mathbb{R}}
\newcommand{\M}{\mathcal{M}}
\newcommand{\Hone}{\mathcal{H}^1}
\newcommand{\Lip}{\mathrm{Lip}_1}
\newcommand{\dive}{\operatorname{div}}
\newcommand{\dist}{\operatorname{dist}}
\newcommand{\res}{\mathbin{\vrule height 1.6ex depth 0pt width 0.13ex\vrule height 0.13ex depth 0pt width 1.3ex}}

\title{\textbf{Numerical approach for the  shape and mass optimization with  the Monge--Kantorovich problem and  a convex Beckmann scheme}}
\author{Babacar Mbaye Ndiaye, Diaraf Seck\\[9pt]
Laboratory of Mathematics of Decision and Numerical Analysis\\
University of Cheikh Anta Diop, Dakar, Senegal.}
\date{}

\begin{document}
\maketitle

\begin{abstract}
In \cite{BBS97}, Bouchitt\'e et al. showed that the optimal allocation of a prescribed amount of conducting material subject to a heat source $f$ can be characterized through a relaxed Monge--Kantorovich problem.
Their analysis also reveals that the optimal material distribution may concentrate on sets of different dimensions.
The key step is the dual problem $\min\{\int d|\nu| : -\dive\nu=f\}$, a Beckmann minimal-flow problem posed in the space of vector measures. We solve this problem numerically for genuinely singular data with a second-order-cone discretisation on a staggered grid, extended to design regions with obstacles and to Dirichlet regions where heat can be exchanged freely. Conic duality yields at the same time a discrete Kantorovich potential, so that the optimal measure $\mu$ and the potential $u$ are computed from a single solve. For curve-to-points data we prove a closed-form description of the optimal pair, which contains the examples announced by Bouchitt\'e et al. \cite{BBS97}, including the one-dimensional concentration produced by a jump of a star-shaped curve. We then test the scheme on six cases: three of our own, and the three scalar examples of Bouchitt\'e and Buttazzo (2001), namely an arc balanced by an exterior point, a rectangle with a Dirichlet region, and a region with a circular obstacle. The discrete cost converges at first order (Richardson-extrapolated errors of order $5\times10^{-5}$ in the single-sink cases), the transport density converges weakly at order $0.7$--$1$, the potential converges uniformly at first order, and the duality gap stays below $5\times10^{-8}$. 
Lower-dimensional components of the optimal measure, including jump rays, obstacle boundaries, and tangent segments, are captured naturally by the method without special treatment. The resulting measure is recovered with the correct line-density distribution along these singular structures.
For the Dirichlet example, the scheme, an independent linear program and the optimality condition all give a transition height $x_0^*=0.3992$, whereas the published value $x_0=0.2431$ yields a transport cost $4.3\%$ higher.
\end{abstract}

\noindent\textbf{Keywords:} Monge--Kantorovich equation, optimal transport, Beckmann problem, mass optimization, shape optimization, measure data, numerical analysis,  simulations. 

\noindent\textbf{MSC 2020:} 49Q10, 49Q22, 49M29, 65K10, 90C25.

\section{Introduction}\label{sec:intro}
In optimal design, the existence of an optimal shape is often guaranteed only in a relaxed sense, and the relaxed optimum may look very different from a classical domain. For mixtures of two conducting materials the relaxed solutions are anisotropic composites (laminates), and when the proportion of the strong material tends to zero, optimal structures tend to concentrate on lower-dimensional networks \cite{AllaireKohn}. To take this into account, and to allow point or line loads, which are excluded from the classical $H^1$ framework for capacity reasons, Bouchitt\'e, Buttazzo and Seppecher \cite{BBS97} proposed to look for the optimal conductivity among \emph{all nonnegative measures} $\mu$ of given mass $m$. For a heat source $f$, a signed measure with finite total variation and $\int df=0$, they consider the energy
\begin{equation}\label{eq:energy}
\mathcal E(\mu)=\inf\Big\{\tfrac12\int|Du|^2\,d\mu-\langle f,u\rangle : u\in\mathcal D(\R^n)\Big\},
\end{equation}
and the mass optimization problem
\begin{equation}\label{eq:massopt}
\max\Big\{\mathcal E(\mu) : \mu\ \text{nonnegative measure},\ \int d\mu=m\Big\}.
\end{equation}
Their main result is that \eqref{eq:massopt} has a solution, and that it can be obtained by solving a relaxed version of the Monge--Kantorovich partial differential equation of Evans and Gangbo \cite{EvansGangbo}, through the pair of dual problems
\begin{align}
I(f)&=\min\big\{-\langle f,\varphi\rangle : \varphi\in\Lip(\R^n)\big\},\label{eq:P6}\\
I(f)&=\max\Big\{-\int d|\nu| : \nu\in\M(\R^n;\R^n),\ -\dive\nu=f\Big\}.\label{eq:P7}
\end{align}
Problem \eqref{eq:P6} is the Kantorovich dual of the Monge transport problem with cost $|x-y|$, and \eqref{eq:P7} is the \emph{Beckmann} minimal-flow problem \cite{Beckmann,Santambrogio}. In \cite{BBS97}, the solution $\nu$ of \eqref{eq:P7} is written $\nu=\theta\mu$ with $\mu=|\nu|$ and $|\theta|=1$; using a Sobolev space $H^1_\mu$ and a tangential gradient $D_\mu$ adapted to the measure $\mu$ \cite{BBS97calc}, the authors show that $\theta=D_\mu w$ for any solution $w$ of \eqref{eq:P6}. The rescaled measure $\mu_0=m\mu/|I(f)|$ is then optimal for \eqref{eq:massopt}. The detailed proofs and the vector case (elasticity) appeared in \cite{BouchitteButtazzo}; see also the survey \cite{ButtazzoDePascale} and the $p$-Laplacian approximation of \cite{BBDP}.

The note \cite{BBS97} ends with examples in which $f$ is the length measure of a plane curve balanced by one or two point sources, and in which the optimal measure has a two-dimensional part and, when the curve has a jump, a one-dimensional part. These examples are the point of the theory: they show that the natural space for the optimal design is a space of measures, not of functions. 
The extended work \cite{BouchitteButtazzo} generalizes the theory to possibly non-convex design regions $\Omega$ with a prescribed-temperature \emph{Dirichlet region} $\Sigma$.
 It also presents three explicit examples: an arc balanced by an exterior point, a rectangle with a Dirichlet region, and a domain containing a circular obstacle around which transport rays are forced to bend.\\
 Let us note that in \cite{Evans}, the author  gives an interesting interpretation of  an electrical problem, as a  shape optimization one. In fact one considers  an insulating medium, into which one  places a fixed amount of some conducting material, whose conductivity (is the inverse resistivity) is described by a nonnegative measure $\sigma.$ One imagines then the resulting steady current flow within $\mathbb{R}^n$ from $\mu_{+}$ to $\mu_{-}$, and asks if one  can optimize the placement of the conducting material so as to minimize the heating induced by the flow, where $\mu_+, \mu_-$ are Radon measures are given  and $\mu_+(\mathbb{R}^n)= \mu_-(\mathbb{R}^n) $.\\
To our knowledge none of these examples has been reproduced numerically.

\paragraph{Numerical background.} Most numerical optimal transport targets the quadratic cost $|x-y|^2$ and absolutely continuous marginals; see the survey of Peyr\'e and Cuturi \cite{PeyreCuturi}. For the linear cost $|x-y|$ (Wasserstein-1, Earth Mover's Distance), which is the setting of \eqref{eq:P6}--\eqref{eq:P7}, notable methods include the $L^1$-regularised primal--dual algorithm of Li, Osher and Gangbo \cite{LiOsherGangbo}, the augmented Lagrangian method of Benamou and Carlier \cite{BenamouCarlier}, and the back-and-forth method of Jacobs and L\'eger \cite{JacobsLeger}. 
Barrett and Prigozhin \cite{BarrettPrigozhin} considered the partial $L^1$ Monge--Kantorovich problem, in which only a prescribed amount of mass is transported between two distributions of possibly different total masses. They derived a variational formulation of this free boundary problem and approximated it with lowest-order Raviart--Thomas finite elements and an augmented Lagrangian method, computing both the optimal transportation domains and the optimal flux. Igbida and Nguyen \cite{IgbidaNguyen} studied the same partial problem for Finsler distance costs, including the Euclidean one, and characterised the optimal active submeasures, the Kantorovich potential and the optimal flow by a Monge--Kantorovich equation with a double obstacle. Both works rely on a flux (Beckmann-type) formulation and allow sources and sinks of unequal mass, a situation close to that of the Dirichlet region in Section~\ref{sec:designregion}, where part of the mass is exchanged with $\Sigma$ instead of being transported to $f^-$.
Facca and Piazzon \cite{FaccaPiazzon} introduced a ``transport energy'', a variant of the Bouchitt\'e et al. \cite{BBS97} functional, whose unique minimiser is the Evans--Gangbo transport density, and studied its gradient flow.\\ In a companion work \cite{NdiayeSeck} we used a second-order-cone discretisation of the Beckmann problem to solve the Evans--Gangbo transport-density system and to reconstruct the optimal map in dimensions one to three, for smooth densities $f^\pm$. These works deal with data that are functions, or with their regularisations. The specific feature of the Bouchitt\'e et al. \cite{BBS97} framework, singular data and singular optimal measures, has received less numerical attention.

\paragraph{Contributions.} This paper does four things.
\begin{enumerate}
\item For data $f=\lambda-\sum_k m_k\delta_{O_k}$, where $\lambda$ is a measure on a rectifiable curve, we give an elementary closed-form solution of \eqref{eq:P6}--\eqref{eq:P7} (Proposition~\ref{prop:exact}). It contains the examples of \cite{BBS97}, including the one-dimensional concentration on a jump ray (Corollary~\ref{cor:polar}), and provides exact references for the numerics.
\item We discretise \eqref{eq:P7} on a staggered grid as a second-order cone program, with the measure data paired against bilinear test functions. Obstacles are handled by removing cells and Dirichlet regions by dropping the mass balance on their cells. The conic dual is a discrete version of \eqref{eq:P6} with the constraint $u=0$ on $\Sigma$, so that a single solve returns the transport density $\mu_h$, the flux direction and a discrete Kantorovich potential $u_h$ (Proposition~\ref{prop:discretedual}).
\item We test the scheme on six examples with known solutions --- three of our own and the three scalar examples of \cite{BouchitteButtazzo} --- and measure convergence in four complementary norms. Lower-dimensional parts of the optimal measure are captured, with the correct line density, without special treatment.
\item For the Dirichlet example of \cite{BouchitteButtazzo} we find, by three independent computations, that the optimal transition height is $x_0^*=0.3992$ rather than the published $x_0=0.2431$ (Section~\ref{sec:dirichlet}).
\end{enumerate}
The article is organized as follows.  Section~\ref{sec:setting} recalls the problem, its extension to design and Dirichlet regions, and proves the exact solutions. Section~\ref{sec:scheme} describes the discretisation. Section~\ref{sec:numerics} presents the simulations and Section~\ref{sec:discussion} discusses them. Finally, in Section~\ref{sec:conclusion}, we present conclusions and perspectives.

\section{The mass optimization problem and exact solutions}\label{sec:setting}
\subsection{The relaxed Monge--Kantorovich equation}
Throughout, $f$ is a signed Radon measure on $\R^n$ with finite total variation, compact support and $\int df=0$, and $\Lip(\R^n)$ is the set of $1$-Lipschitz functions. The following statement summarises \cite[Theorems~1 and~2]{BBS97}; see \cite{BouchitteButtazzo} for the proofs.

\begin{theorem}[Bouchitt\'e--Buttazzo--Seppecher]\label{thm:BBS}
There exist a bounded nonnegative measure $\mu$ and $w\in\Lip(\R^n)$ such that
\begin{equation}\label{eq:MK}
-\dive(\mu D_\mu w)=f,\qquad |D_\mu w|=1\quad\mu\text{-a.e.}
\end{equation}
More precisely, if $\nu$ solves \eqref{eq:P7} and $w$ solves \eqref{eq:P6}, then $\mu=|\nu|$ and $\nu=(D_\mu w)\,\mu$. The measure $\mu_0=\frac{m}{|I(f)|}\,\mu$ solves the mass optimization problem \eqref{eq:massopt}, with temperature $u_0=\frac{|I(f)|}{m}\,w$ and optimal energy $\mathcal E(\mu_0)=-\frac{1}{2m}\,|I(f)|^2$.
\end{theorem}

Thus everything reduces to solving \eqref{eq:P7}: its solution gives the optimal conductivity $\mu$, the direction field $\theta=\nu/|\nu|$, and, through duality, the potential $w$. Note that $I(f)\le 0$, and $|I(f)|=\min\int d|\nu|$ is the Wasserstein-1 distance between $f^+$ and $f^-$.

\begin{remark}[Orientation]\label{rem:orientation}
With the sign conventions of \eqref{eq:P6}--\eqref{eq:P7}, the potential $w$ increases towards $f^+$, and $\nu=(D_\mu w)\mu$ points from $f^-$ towards $f^+$. This is the opposite of the physical motion of mass, which goes from $f^+$ to $f^-$. We keep the convention of \cite{BBS97} throughout.
\end{remark}

\subsection{Design regions and Dirichlet regions}\label{sec:designregion}
In \cite[\S4]{BouchitteButtazzo} the scalar problem is posed in a \emph{design region} $\Omega$ (a connected bounded open set with Lipschitz boundary, in which the material must lie, $\operatorname{spt}\mu\subset\overline\Omega$) with a closed \emph{Dirichlet region} $\Sigma\subset\overline\Omega$ on which the temperature vanishes. Let $d_\Omega$ be the geodesic distance in $\overline\Omega$ and
\[
\mathrm{Lip}_1(\Omega,\Sigma)=\big\{u:\ |u(x)-u(y)|\le d_\Omega(x,y)\ \text{for } x,y\in\overline\Omega,\ u=0\ \text{on }\Sigma\big\}.
\]
Then the analogue of \eqref{eq:P6}--\eqref{eq:P7} reads
\begin{equation}\label{eq:PSigma}
\begin{aligned}
\mathcal I(f,\Omega,\Sigma)&=\sup\big\{\langle f,u\rangle : u\in\mathrm{Lip}_1(\Omega,\Sigma)\big\}\\
&=\inf\Big\{\int d|\nu| : \nu\in\M(\overline\Omega;\R^n),\ -\dive\nu=f\ \text{in }\R^n\setminus\Sigma\Big\},
\end{aligned}
\end{equation}
and the optimality conditions become \cite[(4.1)]{BouchitteButtazzo}
\begin{equation}\label{eq:MKSigma}
-\dive(\mu D_\mu u)=f\ \text{in }\R^n\setminus\Sigma,\qquad u\in\mathrm{Lip}_1(\Omega,\Sigma),\qquad |D_\mu u|=1\ \mu\text{-a.e.},\qquad \mu(\Sigma)=0.
\end{equation}
For $\Omega=\R^n$ and $\Sigma=\emptyset$ we recover \eqref{eq:P6}--\eqref{eq:P7}, with $\mathcal I(f,\R^n,\emptyset)=|I(f)|=-I(f)$. In what follows we use the nonnegative quantity $\mathcal I$ (or $|I|$) for the minimal cost. When $\Sigma\neq\emptyset$, $f$ need not have zero average: in \eqref{eq:PSigma} the flux may enter or leave through $\Sigma$, which acts as a free reservoir.

The transport interpretation \cite[Theorems~4.5 and~4.6]{BouchitteButtazzo} is as follows. $\mathcal I(f,\Omega,\Sigma)$ is the minimal cost of transporting $f^+$ to $f^-$, completed if necessary by a compensating measure on $\Sigma$, for the semidistance
\[
d_{\Omega,\Sigma}(x,y)=\min\big\{d_\Omega(x,y),\ d_\Omega(x,\Sigma)+d_\Omega(y,\Sigma)\big\},
\]
in which travelling through $\Sigma$ is free. For any optimal plan $\gamma$, the measure $\mu=\int \Hone\res S_{x,y}\,d\gamma(x,y)$ is optimal, where $S_{x,y}$ is a minimal path for $d_{\Omega,\Sigma}$ from $x$ to $y$. Two new phenomena appear. If $\Sigma\neq\emptyset$, part of the mass is sent to $\Sigma$ (or drawn from it) instead of being transported to $f^-$. If $\Omega$ is not convex, minimal paths wrap around the obstacles, and $\mu$ may charge $\partial\Omega$.

\subsection{Exact solutions for curve-to-points data}
Let $\Gamma\subset\R^n$ be a compact rectifiable set (in practice a curve), $\lambda=w\,\Hone\res\Gamma$ with $w\geq0$ bounded, and let $S=\{O_1,\dots,O_K\}$ be distinct points with masses $m_k>0$. Consider
\begin{equation}\label{eq:data}
f=\lambda-\sum_{k=1}^K m_k\,\delta_{O_k}.
\end{equation}
Let $\Gamma_k=\{y\in\Gamma : |y-O_k|<|y-O_j|\ \text{for all}\ j\neq k\}$ be the Voronoi part of $\Gamma$ attached to $O_k$, and let $T:\Gamma\to S$ be the nearest-point map, $T(y)=O_k$ on $\Gamma_k$.

\begin{proposition}\label{prop:exact}
Assume that $\lambda(\Gamma\setminus\bigcup_k\Gamma_k)=0$ and that the nearest-point assignment is balanced, $\lambda(\Gamma_k)=m_k$ for every $k$. Set $u(x)=\dist(x,S)$, $\tau_y=(y-T(y))/|y-T(y)|$ and
\begin{equation}\label{eq:exactnu}
\nu=\int_\Gamma \tau_y\,\Hone\res[T(y),y]\;d\lambda(y),\qquad
\mu=\int_\Gamma \Hone\res[T(y),y]\;d\lambda(y).
\end{equation}
Then:
\begin{enumerate}
\item[(i)] $u$ solves \eqref{eq:P6}, and $I(f)=-\int_\Gamma \dist(y,S)\,d\lambda(y)$;
\item[(ii)] $\nu$ solves \eqref{eq:P7}, and $|\nu|=\mu$;
\item[(iii)] $\nu=(Du)\,\mu$ and $|Du|=1$ $\mu$-a.e., so that $(u,\mu)$ satisfies the Monge--Kantorovich equation \eqref{eq:MK}.
\end{enumerate}
\end{proposition}

\begin{proof}
Let $D=\int_\Gamma\dist(y,S)\,d\lambda=\int_\Gamma|y-T(y)|\,d\lambda$. By the balance condition, $\sum_k m_k\varphi(O_k)=\int_\Gamma\varphi(T(y))\,d\lambda(y)$ for every continuous $\varphi$, hence
\[
\langle f,\varphi\rangle=\int_\Gamma\big(\varphi(y)-\varphi(T(y))\big)\,d\lambda(y).
\]
If $\varphi\in\Lip(\R^n)$, the integrand is at most $|y-T(y)|$, so $-\langle f,\varphi\rangle\geq -D$. For $\varphi=u$ the integrand equals $|y-T(y)|-0$, since $T(y)$ is a nearest point of $S$; hence $-\langle f,u\rangle=-D$, which proves (i).

For (ii), take $\varphi\in\mathcal D(\R^n)$. Since $\int_{[a,b]}\tau\cdot\nabla\varphi\,d\Hone=\varphi(b)-\varphi(a)$ for a segment oriented by its unit vector $\tau$,
\[
\langle-\dive\nu,\varphi\rangle=\int_\Gamma\int_{[T(y),y]}\tau_y\cdot\nabla\varphi\,d\Hone\,d\lambda(y)=\int_\Gamma\big(\varphi(y)-\varphi(T(y))\big)d\lambda(y)=\langle f,\varphi\rangle,
\]
so $\nu$ is admissible in \eqref{eq:P7}. Moreover $|\nu|\leq\mu$ and $\mu(\R^n)=D$, so $-\int d|\nu|\geq -D=I(f)$. On the other hand, for any admissible $\nu'$ and any smooth $\varphi$ with $|\nabla\varphi|\leq1$, $-\langle f,\varphi\rangle=-\int\nabla\varphi\cdot d\nu'\geq-\int d|\nu'|$; by density of such $\varphi$ in $\Lip$ (uniformly on compact sets), the value of \eqref{eq:P7} is at most $I(f)$. Hence $\nu$ is optimal, $\int d|\nu|=D=\mu(\R^n)$, and the inequality $|\nu|\leq\mu$ between measures of equal mass forces $|\nu|=\mu$.

For (iii), let $y\in\Gamma_k$ and $x$ in the open segment $(O_k,y)$. For $j\neq k$, the triangle inequality gives $|x-O_k|=|y-O_k|-|y-x|\le|y-O_j|-|y-x|\le|x-O_j|$, so $u(x)=|x-O_k|$ near $x$ outside a $\mu$-negligible set, and $Du(x)=(x-O_k)/|x-O_k|=\tau_y$. Therefore $\nu=(Du)\mu$ and $|Du|=1$ $\mu$-a.e. Since $u$ is differentiable $\mu$-a.e. with gradient tangent to the segments that carry $\mu$, $D_\mu u=Du$ $\mu$-a.e., and \eqref{eq:MK} holds.
\end{proof}

In the plane, with one sink at the origin and $\Gamma$ star-shaped, \eqref{eq:exactnu} can be written in polar coordinates; this gives the formulas of \cite[\S5]{BBS97}.

\begin{corollary}\label{cor:polar}
Let $n=2$, $S=\{0\}$, $\lambda=\Hone\res\Gamma$ and $m_1=\Hone(\Gamma)$.
\begin{enumerate}
\item[(a)] If $\Gamma=\{h(\theta)e_\theta\}$ with $h>0$ Lipschitz and $2\pi$-periodic, and $\Sigma=\{x: |x|\le h(\theta)\}$, then
\begin{equation}\label{eq:polar}
\mu=\frac{\sqrt{h(\theta)^2+h'(\theta)^2}}{r}\,\mathcal L^2\res\Sigma,\qquad u=r,\qquad I(f)=-\int_\Gamma|y|\,d\Hone(y).
\end{equation}
\item[(b)] If $h$ is Lipschitz except for a jump from $h^-$ to $h^+>h^-$ at $\theta_0$, and $\Gamma$ also contains the radial segment $\{\rho e_{\theta_0}: h^-\leq\rho\leq h^+\}$ joining the two branches, then $\mu$ is the measure \eqref{eq:polar} plus the one-dimensional part
\begin{equation}\label{eq:linepart}
\big(h^+-r\vee h^-\big)\,\Hone\res\{re_{\theta_0}: 0\le r\le h^+\}.
\end{equation}
\end{enumerate}
\end{corollary}

\begin{proof}
(a) Parametrise $\Gamma$ by $\theta$: $d\Hone(y)=\sqrt{h^2+h'^2}\,d\theta$. For a test function $\psi$, \eqref{eq:exactnu} gives $\int\psi\,d\mu=\int_0^{2\pi}\sqrt{h^2+h'^2}\int_0^{h(\theta)}\psi(re_\theta)\,dr\,d\theta$, and $dx=r\,dr\,d\theta$ gives \eqref{eq:polar}. (b) The radial segment carries $\lambda=\Hone$, and the point $\rho e_{\theta_0}$ sends its mass along $[0,\rho e_{\theta_0}]$. The line density at radius $r$ is therefore $\int_{r\vee h^-}^{h^+}d\rho$.
\end{proof}

\begin{remark}\label{rem:normalisation}
In \cite{BBS97} the optimal pair is written $\mu_0=\frac cr\sqrt{h^2+h'^2}\,\mathcal H^2\res\Sigma$, $u_0=r/c$ with ``a suitable constant $c>0$''. Theorem~\ref{thm:BBS} identifies this constant as $c=m/|I(f)|$. Our normalisation corresponds to $c=1$, i.e.\ to the solution of \eqref{eq:P7} itself. In the jump case, the one-dimensional part of $\mu_0$ in \cite{BBS97} is the measure \eqref{eq:linepart} multiplied by $c$.
\end{remark}

\section{Discretisation}\label{sec:scheme}
\subsection{Grid and measure data}
When $\Omega=\R^n$ there is an optimal flux supported in the convex hull of $\operatorname{supp} f$ (Proposition~\ref{prop:exact} and \cite[Remark~4.7]{BouchitteButtazzo}), so we may restrict \eqref{eq:P7} to a box $B\supset\operatorname{conv}(\operatorname{supp}f)$ with the no-flux condition $\nu\cdot n=0$ on $\partial B$.
When $\Omega$ is given, we take a box $B$ containing the relevant part of $\overline\Omega$. The box is divided into square cells $C_c$ of side $h$ with centres $x_c$. The \emph{active} cells are those with $x_c\in\overline\Omega$; the cells of the Dirichlet region, $\Sigma_h$, are the active cells adjacent to $\Sigma$. The flux is represented by its \emph{mass fluxes} $F_e$ through the faces $e$ shared by two active cells (positive in the $+x_1$ or $+x_2$ direction). In addition, all other faces, on $\partial B$ or on the boundary of an obstacle, carry no flux, which is the discrete no-flux condition on $\partial\Omega$.

The measure $f$ is represented by the cell charges $M_c=\langle f,\phi_c\rangle$, where $\phi_c$ is the bilinear ($Q_1$) hat function attached to $x_c$. These charges are exact for affine test functions and preserve the total mass. A point mass $m_k\delta_{O_k}$ is paired in the same way, i.e.\ split bilinearly between the four nearest centres (it falls on a single cell when $O_k$ is a cell centre, as in our single-sink tests on odd grids). A curve measure $\lambda$ is sampled by $2\times10^5$ quadrature points along $\Gamma$, each deposited bilinearly on the four surrounding centres.

\subsection{The discrete Beckmann problem}
Let $(\mathrm D F)_c$ be the net outgoing mass flux of cell $c$, and let $\bar F_c\in\R^2$ be the cell-centred flux, i.e.\ the average of the two $x_1$-faces and of the two $x_2$-faces of $C_c$. The discrete version of \eqref{eq:P7} is the second-order cone program
\begin{equation}\label{eq:P7h}
|I_h|=\min_F\ h\sum_{c\ \text{active}}|\bar F_c|\qquad\text{subject to}\qquad -(\mathrm D F)_c=M_c\ \ \text{for every active cell }c\notin\Sigma_h.
\end{equation}
The discrete transport density and flux are $\mu_h=\sum_c h|\bar F_c|\,\mathbf 1_{C_c}/h^2$ and $\nu_h=\bar F_c/h$ on $C_c$; then $\int d\mu_h=|I_h|$. The constraint is an exact discrete mass balance away from $\Sigma_h$; on $\Sigma_h$ no balance is imposed, so these cells can emit or absorb any amount of mass, which is the discrete counterpart of $-\dive\nu=f$ in $\R^n\setminus\Sigma$ in \eqref{eq:PSigma}. Without obstacle and without Dirichlet region every cell is active and balanced.

Writing \eqref{eq:P7h} in mass fluxes rather than in flux densities $\nu=F/h$ and source densities $M_c/h^2$ matters in practice. With densities, a point mass becomes a cell value of size $m_k/h^2$ (about $10^5$ for $N=241$), and the interior-point solver failed at $N=161$; in mass-flux form all data are $O(1)$ and every solve converged.

\subsection{Discrete duality and the Kantorovich potential}
\begin{proposition}\label{prop:discretedual}
The conic dual of \eqref{eq:P7h} is
\begin{equation}\label{eq:P6h}
\max_{u,g}\ \sum_c M_c\,u_c\quad\text{subject to}\quad
\frac{u_{c'}-u_c}{h}=\frac{g_c+g_{c'}}{2}\cdot e,\quad |g_c|\leq1,\quad u_c=0\ \text{on }\Sigma_h,
\end{equation}
for every face $e=(c,c')$ between two active cells and every active cell $c$,
where $e$ is the unit vector from $x_c$ to $x_{c'}$. Strong duality holds, the maximum equals $|I_h|$, and $u=h\,y$, where $y$ is the Lagrange multiplier of the mass-balance constraint in \eqref{eq:P7h} (up to the solver's sign convention), extended by $0$ on $\Sigma_h$.
\end{proposition}

\begin{proof}
Introduce $\sigma_c=\bar F_c$ and the Lagrangian $\sum_c|\sigma_c|+\sum_c g_c\cdot(\bar F_c-\sigma_c)+\sum_c y_c\big(-(\mathrm DF)_c-M_c\big)$, using the unscaled objective $\sum_c|\sigma_c|$. Minimising in $\sigma$ gives $|g_c|\leq1$. Minimising in the face variables $F_e$ gives, for each face $e=(c,c')$, $\tfrac12(g_c+g_{c'})\cdot e=y_{c'}-y_c$, because $F_e$ enters $(\mathrm DF)_c$ with sign $+1$ and $(\mathrm DF)_{c'}$ with sign $-1$. Cells of $\Sigma_h$ carry no constraint, hence no multiplier, which amounts to $y_c=0$ there. The dual objective is $-\sum_c M_cy_c$, and changing $y$ to $-y$ and setting $u=hy$ to restore the factor $h$ gives \eqref{eq:P6h}. Strong duality holds because \eqref{eq:P7h} is feasible (the charges sum to zero on a connected set of active cells, or $\Sigma_h\neq\emptyset$) and its objective is bounded below.
\end{proof}

Problem \eqref{eq:P6h} is a discrete version of \eqref{eq:P6}, and of the first problem in \eqref{eq:PSigma}: the face differences of $u$ are averages of a unit-bounded cell field, which is a discrete $1$-Lipschitz condition. Since only faces between active cells are constrained, the condition is imposed along paths that stay in $\Omega$, i.e.\ with respect to a discrete geodesic distance. The discrete Lipschitz ball is rotationally invariant, because $|g_c|$ is the Euclidean norm. \\
This matters: in \cite{NdiayeSeck} we found that a potential computed from a polyhedral (eight-direction) Lipschitz constraint has a duality bias that does not vanish under refinement for curved potentials. Here the potential comes for free from the flux solve, with no extra problem to solve.

\subsection{Optimal mass distribution}
From $(\mu_h,u_h,I_h)$ the solution of the mass optimization problem follows from Theorem~\ref{thm:BBS}: $\mu_{0,h}=m\mu_h/|I_h|$, $u_{0,h}=|I_h|u_h/m$, and $\mathcal E_h=-|I_h|^2/(2m)$.

\subsection{Implementation}
On an $N\times N$ grid without obstacle, problem \eqref{eq:P7h} has $2N(N-1)$ face unknowns, $N^2$ equality constraints and $N^2$ second-order cones of dimension three; for $N=241$ this is $115\,680$ unknowns. It is written with CVXPY \cite{CVXPY} and solved by the interior-point solver Clarabel \cite{Clarabel} with default tolerances. Wall-clock times on one CPU core range from $0.1$\,s on the coarsest grids to about $50$\,s on the finest ($5\times10^4$--$6\times10^4$ cells); see Tables~\ref{tab:conv} and~\ref{tab:bb}. 

\section{Numerical simulations}\label{sec:numerics}
\subsection{Test cases and error measures}
We use six test cases with known exact solutions. The first three are data of the form \eqref{eq:data} in $B=[-1,1]^2$ that satisfy the hypotheses of Proposition~\ref{prop:exact}, with a single sink at the centre of the box.
\begin{itemize}
\item \textbf{Circle}: $\Gamma=\{|x|=0.6\}$, $\lambda=\Hone\res\Gamma$, one sink at $0$ of mass $|\Gamma|$. Exact $\mu=0.6/r$ on the disc and $|I(f)|=2\pi(0.6)^2=2.26195$.
\item \textbf{Square}: $\Gamma=\partial[-0.5,0.5]^2$, one sink at $0$. Here $h(\theta)=0.5/\cos\theta$ for $|\theta|\le\pi/4$, $\sqrt{h^2+h'^2}=0.5/\cos^2\theta$, and $|I(f)|=4\int_{-1/2}^{1/2}\sqrt{1/4+t^2}\,dt=\sqrt2+\operatorname{arsinh}1=2.29559$.
\item \textbf{Jump}: $h=h^-=0.3$ on $(0,\pi)$ and $h=h^+=0.6$ on $(\pi,2\pi)$, with $\Gamma$ containing the two radial segments at $\theta=0$ and $\theta=\pi$. Then $|I(f)|=\pi\big((h^-)^2+(h^+)^2\big)+(h^+)^2-(h^-)^2=1.68372$, and by Corollary~\ref{cor:polar}(b) each jump ray carries a line measure of total mass $\int_0^{h^+}(h^+-r\vee h^-)\,dr=0.135$.
\end{itemize}
The other three are the scalar examples of \cite[\S5]{BouchitteButtazzo}.
\begin{itemize}
\item \textbf{Arc} (Example~5.5 of \cite{BouchitteButtazzo}): $\Gamma=\{e_\theta : |\theta|\le\pi/4\}$, an arc of the unit circle, balanced by a sink at the exterior point $O=(2,0)$, $f=\Hone\res\Gamma-\tfrac\pi2\,\delta_O$, in $B=[0.5,2.3]\times[-0.9,0.9]$. By Proposition~\ref{prop:exact}, $\mu$ is the fan of segments $[y,O]$, $y\in\Gamma$, and $\mathcal I=\int_{-\pi/4}^{\pi/4}\sqrt{5-4\cos\theta}\,d\theta=1.84366$.
\item \textbf{Dirichlet region} (Example~5.6): $\Omega=(0,1)^2$, $\Sigma=[\tfrac13,\tfrac23]\times\{1\}$, $f=2\Hone\res(\{0\}\times[0,1])-\Hone\res(\{1\}\times[0,1])$. The average of $f$ is $1$, and the excess is absorbed by $\Sigma$. The exact solution is discussed in Section~\ref{sec:dirichlet}; its cost is $\mathcal I=1.45320$.
\item \textbf{Obstacle} (Example~5.7): $\Omega=\R^2\setminus\overline{B_1(0)}$, $f=\Hone\res S-2\delta_A$ with $S=\{-2\}\times[-1,1]$, in $B=[-2.25,2.25]\times[-1.35,1.35]$. The text of \cite{BouchitteButtazzo} places the sink at $A=(1,0)$, on the obstacle, but Figure~6 there shows it at $(2,0)$; we use $A=(2,0)$, which matches the figure and keeps $A$ off the obstacle. Every segment $[y,A]$, $y\in S$, crosses the disc, so the geodesic from $y$ consists of a tangent segment to the circle, an arc of the circle, and the tangent segment from $q_\pm=(\tfrac12,\pm\tfrac{\sqrt3}2)$ to $A$. Integrating its length gives $\mathcal I=8.68247$; we checked the geodesic lengths against a visibility-graph computation to six digits.
\end{itemize}

We report four error measures, each probing a different object:
\begin{enumerate}
\item the relative error of the cost, $|I_h-I|/|I|$;
\item a \emph{weak} (coarse-grained) error of the transport density, $\sum_Q|\mu_h(Q)-\mu(Q)|/\mu(B)$, summed over a fixed $20\times20$ partition of $B$ into blocks $Q$. It is a coarse-grained proxy for weak convergence of measures, and it applies equally to the absolutely continuous and to the one-dimensional parts of $\mu$. The exact block masses $\mu(Q)$ are computed by sampling the segments in \eqref{eq:exactnu};
\item the direction error, the median angle between $\nu_h$ and the exact direction (for one sink, $(x-O)/|x-O|$; in general, the direction of the cell average of the exact $\nu$), over the cells where $|\nu_h|>0.05\max|\nu_h|$ and at distance more than $3h$ from the sinks;
\item the uniform error of the potential on the transport set, $\max_{\operatorname{supp}\mu}|u_h-u|$, after removing the additive constant (the potential is unique only up to a constant, and only on the transport set). The exact potential is $|x-O|$ for one sink and the geodesic distance to $A$ for the obstacle. In the Dirichlet example the exact potential $u^*$ is given in Section~\ref{sec:dirichlet}, and no constant is removed, since both $u^*$ and $u_h$ vanish on $\Sigma$.
\end{enumerate}

\begin{figure}[t]
\centering
\includegraphics[width=\textwidth]{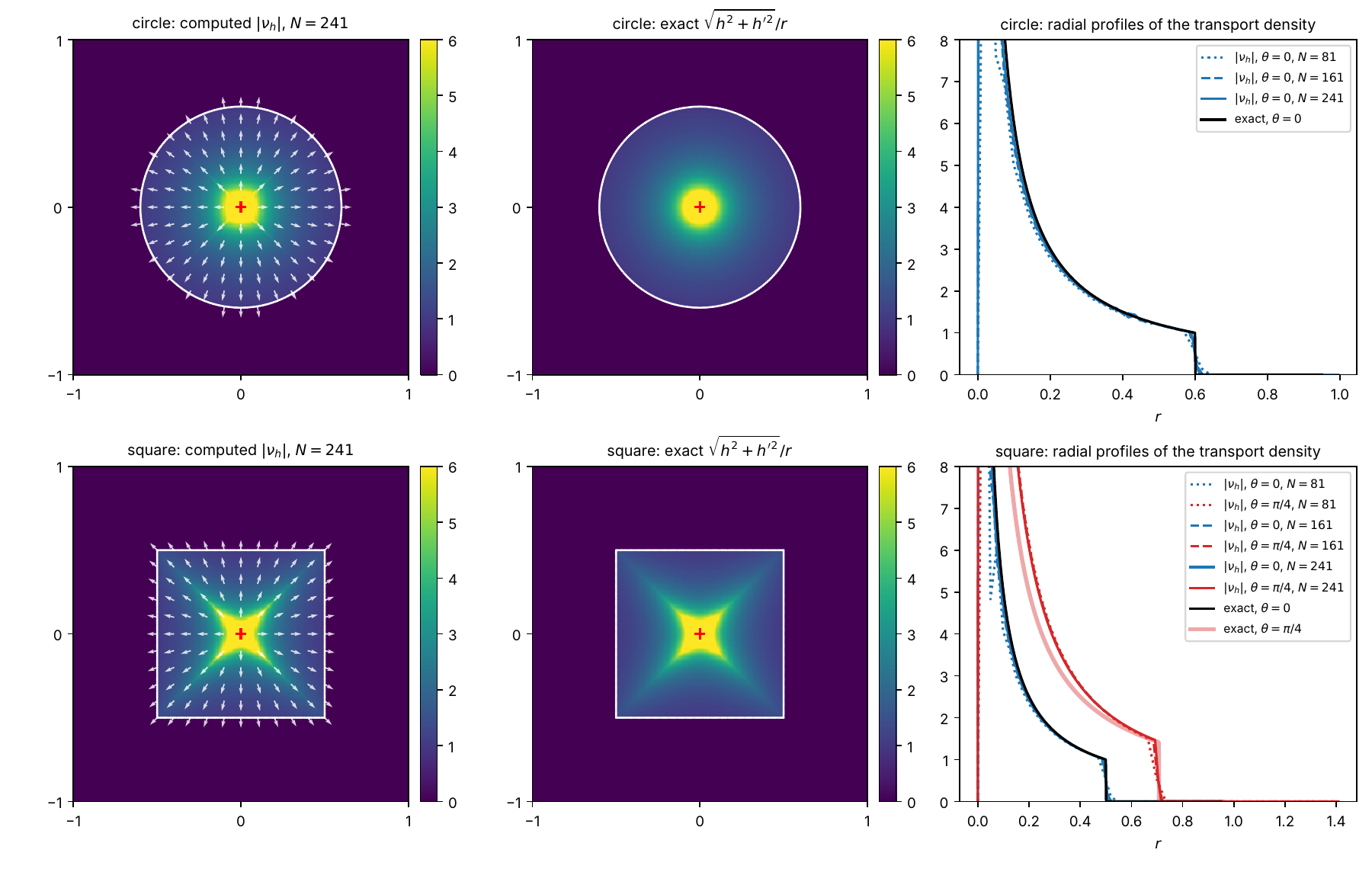}
\caption{Circle (top) and square (bottom). Left: computed transport density $|\nu_h|$ for $N=241$, with unit arrows showing the direction of $\nu_h$ (pointing away from the sink, see Remark~\ref{rem:orientation}), the source curve $\Gamma$ (white) and the sink (red cross). Middle: the exact density $\sqrt{h^2+h'^2}/r$ of Corollary~\ref{cor:polar}. Right: radial profiles for $N=81,161,241$ against the exact profiles; for the square, the profiles along a median ($\theta=0$) and along a diagonal ($\theta=\pi/4$) are shown.}
\label{fig:circle-square}
\end{figure}

\subsection{Star-shaped curves: circle and square}
Figure~\ref{fig:circle-square} compares the computed and exact transport densities. In both cases the scheme reproduces the $1/r$ singularity at the sink, the jump of $\mu$ across $\Gamma$, and the angular structure: for the square, the density is larger along the diagonals, by the factor $1/\cos^2\theta$, because the corners are the points of $\Gamma$ farthest from the sink. The radial profiles agree with the exact ones away from a neighbourhood of the sink of a few cells. The median direction error is about $1^\circ$ on every grid finer than $N=81$ (Table~\ref{tab:conv}). Very close to the sink the discrete density shows a slight preference for the grid axes and diagonals; this is visible as a square-shaped core in Figure~\ref{fig:circle-square} and is discussed in Section~\ref{sec:discussion}.

\subsection{A jump: the one-dimensional part of the optimal measure}
\begin{figure}[t]
\centering
\includegraphics[width=\textwidth]{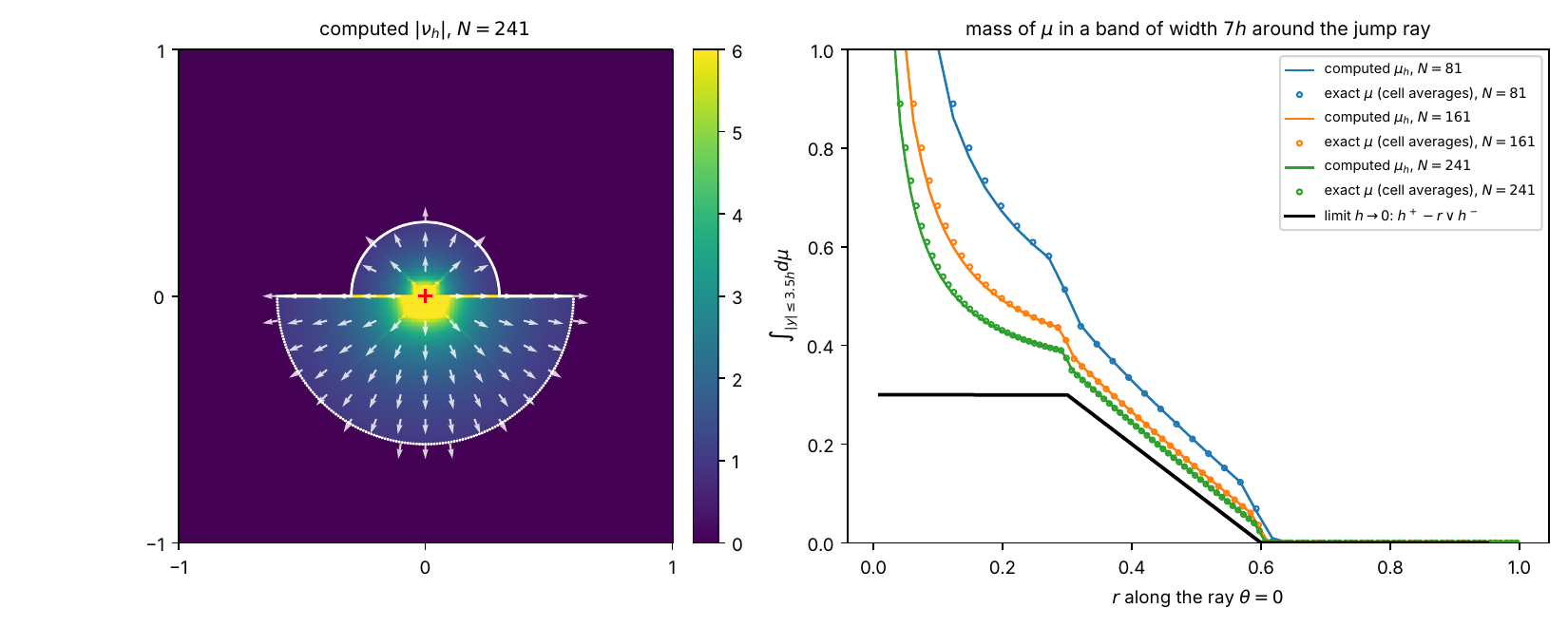}
\caption{Curve with a jump ($h^-=0.3$ on the upper half, $h^+=0.6$ on the lower half). Left: computed $|\nu_h|$, $N=241$; the jump rays $\theta=0,\pi$ carry a concentrated (one-dimensional) part. Right: mass of $\mu$ in the band $|x_2|\le3.5h$ around the ray $\theta=0$, computed (lines) and exact on the same grid (circles), for $N=81,161,241$; the black curve is the limit $h^+-r\vee h^-$ of \eqref{eq:linepart}.}
\label{fig:jump}
\end{figure}

This is the example in which the Bouchitt\'e et al. \cite{BBS97} optimal measure is not absolutely continuous. Figure~\ref{fig:jump} (left) shows that the computed density concentrates on the jump ray, which appears as a bright line one cell thick. To quantify this concentration, the right panel shows the mass of $\mu_h$ in the band $|x_2|\le 3.5h$ around the ray $\theta=0$, as a function of $r$. It is compared with the same quantity for the exact $\mu$ on the same grid. The two agree to within about $3\%$ for $r\gtrsim 0.1$ on all grids. As $h\to0$ the diffuse contribution to the band, of order $h/r$, vanishes, and the band mass converges to the line density $h^+-r\vee h^-$ of Corollary~\ref{cor:polar}(b). The scheme thus resolves a measure supported on a segment with no special treatment, no regularisation and no a priori knowledge of where the concentration occurs.

\subsection{An arc balanced by an exterior point (Example 5.5 of \cite{BouchitteButtazzo})}\label{sec:arc}
\begin{figure}[t]
\centering
\includegraphics[width=\textwidth]{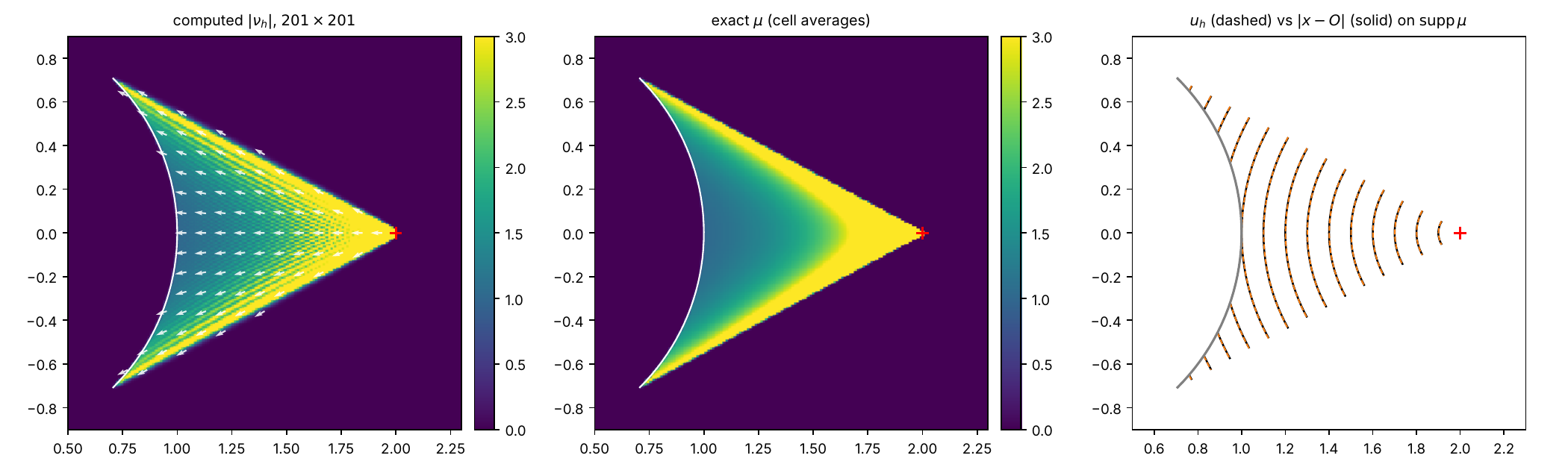}
\caption{Example 5.5 of \cite{BouchitteButtazzo}: the arc $\{e_\theta:|\theta|\le\pi/4\}$ (white) balanced by $\frac\pi2\delta_O$, $O=(2,0)$ (red cross). Left: computed $|\nu_h|$ on the $201\times201$ grid, with unit arrows. Middle: exact transport density (cell averages of the fan of segments $[y,O]$). Right: level sets of $u_h$ (dashed) and of $|x-O|$ (solid) on the transport set.}
\label{fig:arc}
\end{figure}

Here the sink lies outside the region enclosed by the source curve, so the transport set is a fan of segments converging to $O$ (Figure~\ref{fig:arc}). Besides the $1/\rho$ concentration at $O$ ($\rho=|x-O|$), the exact density is large along the two edges of the fan. Near the endpoints $e_{\pm\pi/4}$ the arc is almost aligned with the rays to $O$: the angle between the tangent and the ray is only about $16^\circ$, so many source points send their mass along nearly the same lines. This is the darkening of the edges visible in \cite[Fig.~4]{BouchitteButtazzo}, and the computed $\mu_h$ reproduces it. The cost converges monotonically from below at order $0.96$, with a relative error $8.7\times10^{-4}$ on the $201\times201$ grid. The weak error of $\mu_h$ converges at order $0.90$, the median direction error is $0.65^\circ$, and the level sets of $u_h$ coincide with the circles $|x-O|=$ const (Figure~\ref{fig:arc}, right; uniform error $1.7\times10^{-3}$). The faint streaks in $\mu_h$ inside the fan are the grid anisotropy discussed in Section~\ref{sec:discussion}.

\subsection{A Dirichlet region (Example 5.6 of \cite{BouchitteButtazzo})}\label{sec:dirichlet}
\paragraph{Structure of the solution.} The left side carries mass $2$ and the right side only $1$, so at least one unit of mass must be absorbed by $\Sigma$. Following \cite{BouchitteButtazzo}, an optimal plan has the following form, for some $x_0\in(0,\frac12)$:
\begin{itemize}
\item the lower part $\{0\}\times[0,x_0]$ of the left side is transported directly to the lower part $\{1\}\times[0,2x_0]$ of the right side, along the segments from $(0,y)$ to $(1,2y)$;
\item the upper part $\{0\}\times[x_0,1]$ of the left side is sent to the endpoint $A=(\frac13,1)$ of $\Sigma$;
\item the upper part $\{1\}\times[2x_0,1]$ of the right side is supplied from the endpoint $B=(\frac23,1)$.
\end{itemize}
The cost of this plan is
\[
\mathcal I(x_0)=2\int_0^{x_0}\!\!\sqrt{1+y^2}\,dy+2\int_{x_0}^1\!\!\sqrt{\tfrac19+(1-y)^2}\,dy+\int_{2x_0}^1\!\!\sqrt{\tfrac19+(1-y)^2}\,dy .
\]
Moving the threshold from $x_0$ to $x_0+dx_0$ sends $2\,dx_0$ more mass directly, at cost $\sqrt{1+x_0^2}$ per unit, instead of through $A$ and $B$, at cost $|(0,x_0)-A|+|(1,2x_0)-B|$. The optimal threshold therefore balances the two routes,
\begin{equation}\label{eq:x0}
\sqrt{1+x_0^2}=\sqrt{\tfrac19+(1-x_0)^2}+\sqrt{\tfrac19+(1-2x_0)^2},
\end{equation}
whose unique root in $(0,\frac12)$ is $x_0^*=0.399154$, with $\mathcal I(x_0^*)=1.453195$. (For a rectangle $[0,L]\times[0,1]$ one replaces $1$ by $L^2$ under the first root and $\frac19$ by $\frac{L^2}9$.) The formula $x_0=\big(\frac{9-\sqrt{9+28L^2}}{12}\big)^+$ of \cite{BouchitteButtazzo} gives $x_0=0.243103$ for $L=1$, and with this threshold the plan above costs $\mathcal I(0.243103)=1.515087$, which is $4.3\%$ more than $\mathcal I(x_0^*)$.

\paragraph{Optimality of $x_0^*$.} Optimality follows from a dual certificate. All the segments of the lower family lie on lines through the point $F=(-1,0)$. Define $u^*$ on the transport set by
\[
u^*(x)=\begin{cases}|x-A| & \text{on the segments to }A,\\ -|x-B| & \text{on the segments from }B,\\ c^*-|x-F| & \text{on the lower family},\end{cases}
\]
with $c^*=\sqrt{1+(x_0^*)^2}+|(0,x_0^*)-A|$. The two formulas agree at $(0,x_0^*)$ by the choice of $c^*$, and at $(1,2x_0^*)$ by \eqref{eq:x0}. Moreover $u^*=0$ on $\Sigma$, and $u^*$ decreases with unit slope along every path of the plan, so $\langle f,u^*\rangle$ equals the cost of the plan (both equal $1.4531954$ to machine precision). If $u^*$ is $1$-Lipschitz on the transport set together with $\Sigma$, its McShane extension belongs to $\mathrm{Lip}_1(\Omega,\Sigma)$ (since $\Omega$ is convex), and weak duality in \eqref{eq:PSigma} proves that the plan with $x_0^*$ is optimal. We checked the Lipschitz condition on $10^4$ random points of the transport set and of $\Sigma$; the largest value of $|u^*(p)-u^*(q)|-|p-q|$ was $1.1\times10^{-16}$, which is equality along rays. This check is numerical, not an analytic proof. Two further independent computations agree. A point-to-point linear program with cost $d_{\Omega,\Sigma}$ on $600$ source and $600$ target points gives cost $1.453196$ and a direct-transport threshold of $0.3992$. And the Beckmann scheme gives the threshold through the flux across the line $x_1=\frac12$, which is crossed only by the direct transport and therefore equals $2x_0$: on the five grids this yields $x_{0,h}=0.3958,\ 0.3972,\ 0.3982,\ 0.3972,\ 0.3989$. We could not reconcile the published formula with the data as stated; it may correspond to a different normalisation of the source term. The qualitative structure of the solution described in \cite{BouchitteButtazzo} is unaffected.

\begin{figure}[t]
\centering
\includegraphics[width=\textwidth]{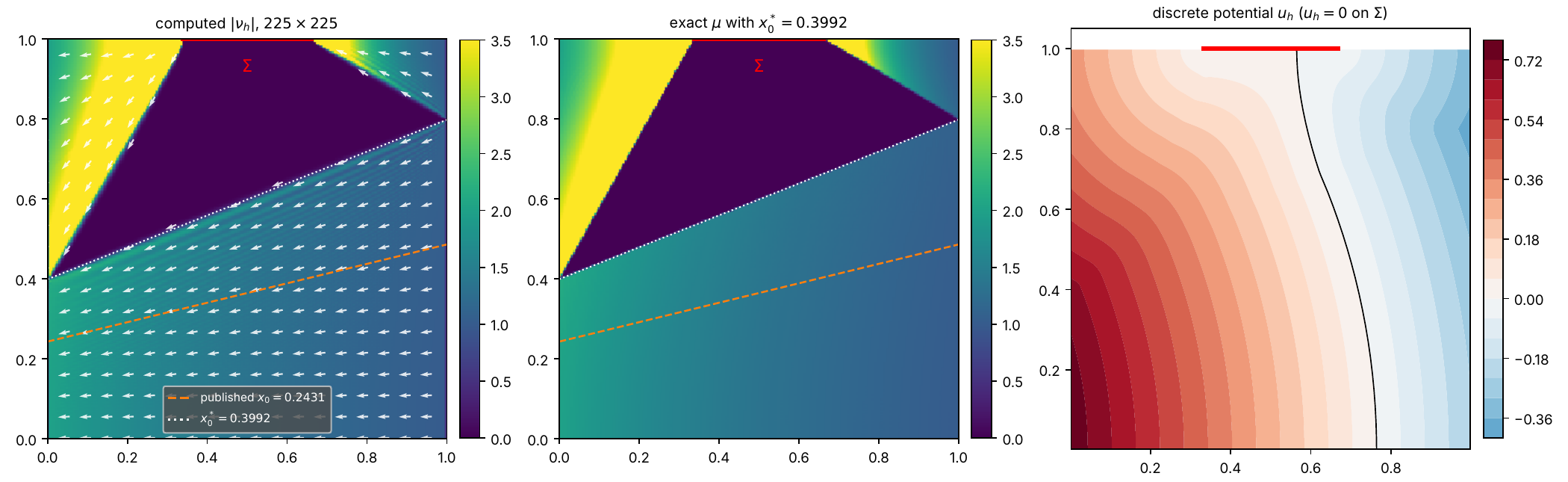}
\caption{Example 5.6 of \cite{BouchitteButtazzo}: $f=2\Hone\res(\{0\}\times[0,1])-\Hone\res(\{1\}\times[0,1])$ with the Dirichlet region $\Sigma$ (red). Left: computed $|\nu_h|$ ($225\times225$) with unit arrows. Middle: exact transport density for $x_0^*=0.3992$. In both panels the dotted white line joins $(0,x_0^*)$ to $(1,2x_0^*)$ and the dashed orange line joins $(0,x_0)$ to $(1,2x_0)$ for the published value $x_0=0.2431$. Right: discrete potential $u_h$, which vanishes on $\Sigma_h$, with its zero level set.}
\label{fig:dirichlet}
\end{figure}

\paragraph{Numerical results.} Figure~\ref{fig:dirichlet} shows the computed density, the exact density for $x_0^*$, and the discrete potential. The three families of segments are clearly separated, the region between them is empty, and the transition lies on the line through $(0,x_0^*)$ and $(1,2x_0^*)$, well above the published one. The cost converges from below at order $1.07$ (relative error $4.0\times10^{-3}$ on the $225\times225$ grid), and the weak error at order $0.94$. Because $u_h=0$ on $\Sigma_h$ holds by construction (Proposition~\ref{prop:discretedual}), the potential needs no additive normalisation; its uniform error on the transport set is $1.5\times10^{-3}$ on the finest grid, against $u^*$ above.

\subsection{An obstacle (Example 5.7 of \cite{BouchitteButtazzo})}\label{sec:obstacle}
\paragraph{Exact solution.} The source $S$ is symmetric, and the mass of each half of $S$ wraps around the corresponding side of the disc. For a source point $(-2,t)$ with $t>0$, the geodesic leaves $S$ along the tangent to the circle, which it reaches at an angle $\alpha(t)\in[\frac\pi2,\frac{2\pi}3)$. It then follows the circle down to the angle $\frac\pi3$, and leaves along the tangent segment $[q_+,A]$. Consequently, $\mu$ has three parts:
\begin{itemize}
\item a two-dimensional part on the two fans of tangent segments leaving $S$;
\item a one-dimensional part on the arcs $\{e_\phi:\frac\pi3\le|\phi|<\frac{2\pi}3\}$ of $\partial\Omega$, whose line density at $e_\phi$ is the mass of the sources whose geodesic has already joined the circle; it equals $1$ on $\frac\pi3\le|\phi|\le\frac\pi2$;
\item a one-dimensional part of line density $1$ on each tangent segment $[q_\pm,A]$, which carries the whole mass of one half of $S$.
\end{itemize}
In \cite{BouchitteButtazzo} the optimal measure is written $\alpha\,\mathcal H^2\res\Omega+\beta\,\Hone\res\partial\Omega$. The tangent segments $[q_\pm,A]$, which appear as thick lines in Figure~6 there, also carry a one-dimensional part, but they lie in the interior of $\Omega$, not on $\partial\Omega$.

\begin{figure}[t]
\centering
\includegraphics[width=\textwidth]{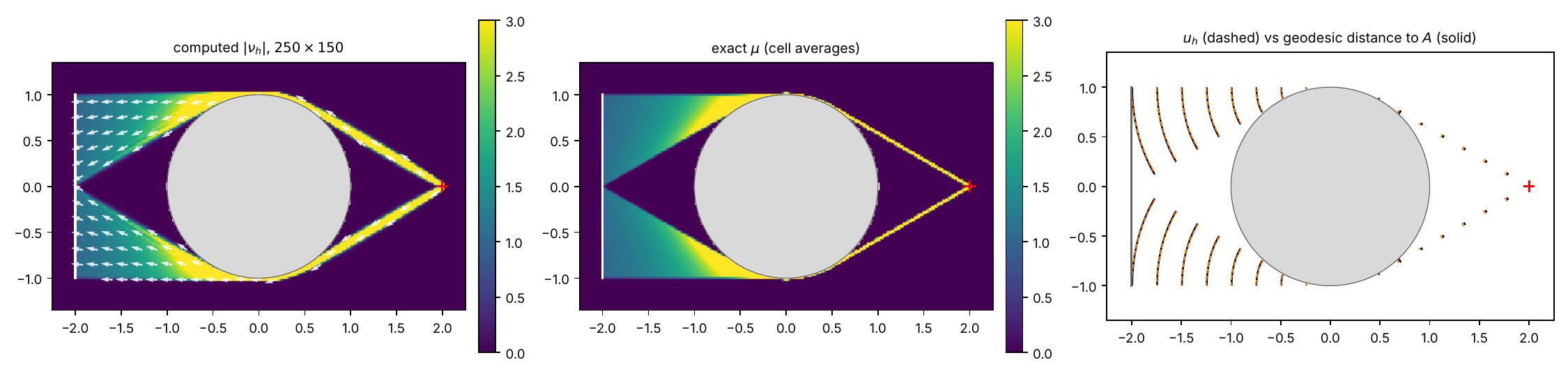}
\caption{Example 5.7 of \cite{BouchitteButtazzo}: the source $\Hone\res S$, $S=\{-2\}\times[-1,1]$ (white), balanced by $2\delta_A$, $A=(2,0)$ (red cross), around the obstacle $\overline{B_1(0)}$ (grey). Left: computed $|\nu_h|$ ($250\times150$ cells, $h=0.018$) with unit arrows. Middle: exact transport density (cell averages), with one-dimensional parts on the arcs of the circle and on the tangent segments to $A$. Right: level sets of $u_h$ (dashed) and of the geodesic distance to $A$ (solid) on the transport set.}
\label{fig:obstacle}
\end{figure}

\paragraph{Numerical results.} The obstacle is represented by removing the cells whose centre lies in the closed unit disc. No other change to the scheme is needed: the no-flux condition on the cut faces forces the discrete flux around the obstacle. Figure~\ref{fig:obstacle} shows that the scheme finds the geodesic structure: the two fans, the concentration of $\mu_h$ along the upper and lower arcs of the circle, and the two tangent segments to $A$. The level sets of $u_h$ follow those of the geodesic distance to $A$. The one-dimensional parts are captured as bands of a few cells. We measured the band around the midpoint of $[q_+,A]$: the mass per unit length of $\mu_h$ in the band is $1.04,\ 0.99,\ 0.99,\ 1.01,\ 1.00$ on the five grids, against the exact line density $1$. The width of the band (standard deviation across the segment) is $0.069,\ 0.044,\ 0.033,\ 0.027,\ 0.023\approx1.3h$, and the band is shifted outwards by about $h$. Both quantities therefore vanish linearly with $h$. The cost is approximated from \emph{above} ($I_h>I$), because the staircase obstacle made of whole cells is slightly larger than the disc, so discrete paths around it are longer. The relative error decreases from $1.1\times10^{-2}$ to about $3.5\times10^{-3}$, but not monotonically on the last two grids, where the staircase error depends on how the circle falls on the grid. The observed orders are about $0.7$ for the cost, the weak error and the potential. The weak error is larger in this example ($0.26$ on the finest grid) because the measure is dominated by line parts, whose $O(h)$ outward shift moves mass between the $0.1$-blocks.

\subsection{Convergence}\label{sec:convergence}
\begin{table}[p]
\centering
\small
\caption{Convergence for the three single-sink tests of Proposition~\ref{prop:exact} on six $N\times N$ grids of $B=[-1,1]^2$. $I_h$: discrete cost $\int d\mu_h$; weak: coarse-grained error of $\mu_h$; angle: median direction error; $\|u_h-u\|_\infty$: uniform potential error on $\operatorname{supp}\mu$; gap: relative duality gap between \eqref{eq:P7h} and \eqref{eq:P6h}; time: Clarabel wall-clock time.}
\label{tab:conv}
\begin{tabular}{@{}lrcccccc r@{}}
\toprule
case & $N$ & $I_h$ & $|I_h-I|/I$ & weak & angle ($^\circ$) & $\|u_h-u\|_\infty$ & gap & time (s)\\
\midrule
\multirow{6}{*}{\shortstack[l]{circle\\$I=2.26195$}}
 & 41 & 2.15654 & $4.66\cdot10^{-2}$ & 0.090 & 1.64 & $2.80\cdot10^{-2}$ & $9\cdot10^{-10}$ & 0.1\\
 & 81 & 2.20791 & $2.39\cdot10^{-2}$ & 0.051 & 0.99 & $1.43\cdot10^{-2}$ & $4\cdot10^{-9}$ & 0.3\\
 & 121 & 2.22562 & $1.61\cdot10^{-2}$ & 0.036 & 1.00 & $9.63\cdot10^{-3}$ & $8\cdot10^{-10}$ & 1.1\\
 & 161 & 2.23458 & $1.21\cdot10^{-2}$ & 0.027 & 1.02 & $7.25\cdot10^{-3}$ & $3\cdot10^{-9}$ & 7.0\\
 & 201 & 2.24000 & $9.70\cdot10^{-3}$ & 0.022 & 1.00 & $5.82\cdot10^{-3}$ & $2\cdot10^{-9}$ & 12.2\\
 & 241 & 2.24363 & $8.10\cdot10^{-3}$ & 0.019 & 1.02 & $4.86\cdot10^{-3}$ & $7\cdot10^{-9}$ & 18.4\\
\midrule
\multirow{6}{*}{\shortstack[l]{square\\$I=2.29559$}}
 & 41 & 2.18121 & $4.98\cdot10^{-2}$ & 0.116 & 1.75 & $2.87\cdot10^{-2}$ & $9\cdot10^{-9}$ & 0.1\\
 & 81 & 2.23690 & $2.56\cdot10^{-2}$ & 0.066 & 1.14 & $1.47\cdot10^{-2}$ & $1\cdot10^{-9}$ & 0.4\\
 & 121 & 2.25612 & $1.72\cdot10^{-2}$ & 0.046 & 1.14 & $9.86\cdot10^{-3}$ & $5\cdot10^{-10}$ & 1.8\\
 & 161 & 2.26586 & $1.30\cdot10^{-2}$ & 0.036 & 1.14 & $7.43\cdot10^{-3}$ & $2\cdot10^{-9}$ & 9.5\\
 & 201 & 2.27174 & $1.04\cdot10^{-2}$ & 0.029 & 1.14 & $5.96\cdot10^{-3}$ & $2\cdot10^{-9}$ & 18.2\\
 & 241 & 2.27568 & $8.67\cdot10^{-3}$ & 0.024 & 1.15 & $4.97\cdot10^{-3}$ & $2\cdot10^{-9}$ & 28.4\\
\midrule
\multirow{6}{*}{\shortstack[l]{jump\\$I=1.68372$}}
 & 41 & 1.59392 & $5.33\cdot10^{-2}$ & 0.083 & 1.05 & $2.49\cdot10^{-2}$ & $6\cdot10^{-9}$ & 0.1\\
 & 81 & 1.63753 & $2.74\cdot10^{-2}$ & 0.046 & 0.82 & $1.28\cdot10^{-2}$ & $5\cdot10^{-10}$ & 0.4\\
 & 121 & 1.65263 & $1.85\cdot10^{-2}$ & 0.033 & 0.65 & $8.63\cdot10^{-3}$ & $5\cdot10^{-9}$ & 1.7\\
 & 161 & 1.66029 & $1.39\cdot10^{-2}$ & 0.027 & 0.58 & $6.50\cdot10^{-3}$ & $2\cdot10^{-9}$ & 12.0\\
 & 201 & 1.66492 & $1.12\cdot10^{-2}$ & 0.020 & 0.53 & $5.22\cdot10^{-3}$ & $5\cdot10^{-9}$ & 19.8\\
 & 241 & 1.66802 & $9.32\cdot10^{-3}$ & 0.017 & 0.47 & $4.35\cdot10^{-3}$ & $2\cdot10^{-9}$ & 32.6\\
\bottomrule
\end{tabular}

\vspace{1.2em}
\caption{Single-sink tests: observed orders (least-squares fit of $\log(\text{error})$ against $\log h$, $N\ge81$), first-order Richardson extrapolation $I_R=(N_2I_{h_2}-N_1I_{h_1})/(N_2-N_1)$ from $N_1=201$, $N_2=241$, and the corresponding optimal energy $\mathcal E(\mu_0)=-I^2/(2m)$ of the mass optimization problem \eqref{eq:massopt} for $m=1$.}
\label{tab:orders}
\begin{tabular}{@{}lccccc@{}}
\toprule
case & order of $|I_h-I|$ & order of weak error & $I_R$ & $|I_R-I|/I$ & $\mathcal E(\mu_0)$, $m=1$\\
\midrule
circle & 0.99 & 0.92 & 2.26185 & $4.3\cdot10^{-5}$ & $-2.5582$\\
square & 0.99 & 0.92 & 2.29548 & $4.9\cdot10^{-5}$ & $-2.6349$\\
jump & 0.99 & 0.91 & 1.68361 & $6.1\cdot10^{-5}$ & $-1.4175$\\
\bottomrule
\end{tabular}
\end{table}

\begin{table}[t]
\centering
\small
\caption{Convergence for the three examples of \cite{BouchitteButtazzo}. Columns as in Table~\ref{tab:conv}; $h$ is the cell size. In the Dirichlet example the potential error is measured without any additive normalisation, since $u_h=0$ on $\Sigma_h$. Below: observed orders ($h$ excluding the coarsest grid) and the sign of $I_h-I$ on the finest grid.}
\label{tab:bb}
\setlength{\tabcolsep}{3.5pt}\footnotesize
\begin{tabular}{@{}lccccccccr@{}}
\toprule
case & grid & $h$ & $I_h$ & $|I_h-I|/I$ & weak & angle ($^\circ$) & $\|u_h-u\|_\infty$ & gap & time (s)\\
\midrule
\multirow{5}{*}{\shortstack[l]{arc (Ex.~5.5)\\$\mathcal I=1.84366$}}
 & $41\times41$ & 0.0439 & 1.83520 & $4.58\cdot10^{-3}$ & 0.206 & 1.85 & $9.58\cdot10^{-3}$ & $2\cdot10^{-8}$ & 0.1\\
 & $81\times81$ & 0.0222 & 1.83978 & $2.10\cdot10^{-3}$ & 0.103 & 0.92 & $4.12\cdot10^{-3}$ & $2\cdot10^{-8}$ & 0.7\\
 & $121\times121$ & 0.0149 & 1.84029 & $1.83\cdot10^{-3}$ & 0.081 & 0.86 & $3.83\cdot10^{-3}$ & $3\cdot10^{-8}$ & 2.3\\
 & $161\times161$ & 0.0112 & 1.84133 & $1.26\cdot10^{-3}$ & 0.067 & 0.80 & $2.56\cdot10^{-3}$ & $4\cdot10^{-8}$ & 20.4\\
 & $201\times201$ & 0.0090 & 1.84205 & $8.73\cdot10^{-4}$ & 0.043 & 0.65 & $1.70\cdot10^{-3}$ & $4\cdot10^{-8}$ & 33.7\\
\midrule
\multirow{5}{*}{\shortstack[l]{Dirichlet (Ex.~5.6)\\$\mathcal I=1.45320$}}
 & $45\times45$ & 0.0222 & 1.42413 & $2.00\cdot10^{-2}$ & 0.113 & 0.32 & $7.33\cdot10^{-3}$ & $1\cdot10^{-8}$ & 0.2\\
 & $90\times90$ & 0.0111 & 1.43684 & $1.13\cdot10^{-2}$ & 0.051 & 1.29 & $7.79\cdot10^{-3}$ & $1\cdot10^{-8}$ & 0.9\\
 & $135\times135$ & 0.0074 & 1.44345 & $6.71\cdot10^{-3}$ & 0.037 & 1.23 & $2.41\cdot10^{-3}$ & $1\cdot10^{-8}$ & 2.7\\
 & $180\times180$ & 0.0056 & 1.44501 & $5.63\cdot10^{-3}$ & 0.027 & 1.08 & $3.94\cdot10^{-3}$ & $9\cdot10^{-9}$ & 24.1\\
 & $225\times225$ & 0.0044 & 1.44734 & $4.03\cdot10^{-3}$ & 0.021 & 1.22 & $1.46\cdot10^{-3}$ & $2\cdot10^{-8}$ & 48.4\\
\midrule
\multirow{5}{*}{\shortstack[l]{obstacle (Ex.~5.7)\\$\mathcal I=8.68247$}}
 & $50\times30$ & 0.0900 & 8.78084 & $1.13\cdot10^{-2}$ & 0.784 & 3.89 & $7.33\cdot10^{-2}$ & $2\cdot10^{-8}$ & 0.1\\
 & $100\times60$ & 0.0450 & 8.74050 & $6.68\cdot10^{-3}$ & 0.494 & 2.33 & $4.33\cdot10^{-2}$ & $2\cdot10^{-8}$ & 0.4\\
 & $150\times90$ & 0.0300 & 8.72019 & $4.34\cdot10^{-3}$ & 0.388 & 2.14 & $2.91\cdot10^{-2}$ & $2\cdot10^{-8}$ & 1.3\\
 & $200\times120$ & 0.0225 & 8.71220 & $3.42\cdot10^{-3}$ & 0.297 & 2.11 & $2.35\cdot10^{-2}$ & $2\cdot10^{-8}$ & 2.5\\
 & $250\times150$ & 0.0180 & 8.71434 & $3.67\cdot10^{-3}$ & 0.264 & 2.40 & $2.17\cdot10^{-2}$ & $3\cdot10^{-8}$ & 4.9\\
\bottomrule
\end{tabular}

\vspace{0.8em}
\begin{tabular}{@{}lcccc@{}}
\toprule
case & order of $|I_h-I|$ & order of weak error & order of $\|u_h-u\|_\infty$ & sign of $I_h-I$\\
\midrule
arc (Ex.~5.5) & 0.96 & 0.90 & 0.96 & $-$\\
Dirichlet (Ex.~5.6) & 1.07 & 0.94 & irregular & $-$\\
obstacle (Ex.~5.7) & 0.71 & 0.71 & 0.77 & $+$\\
\bottomrule
\end{tabular}
\end{table}

\begin{figure}[t]
\centering
\includegraphics[width=\textwidth]{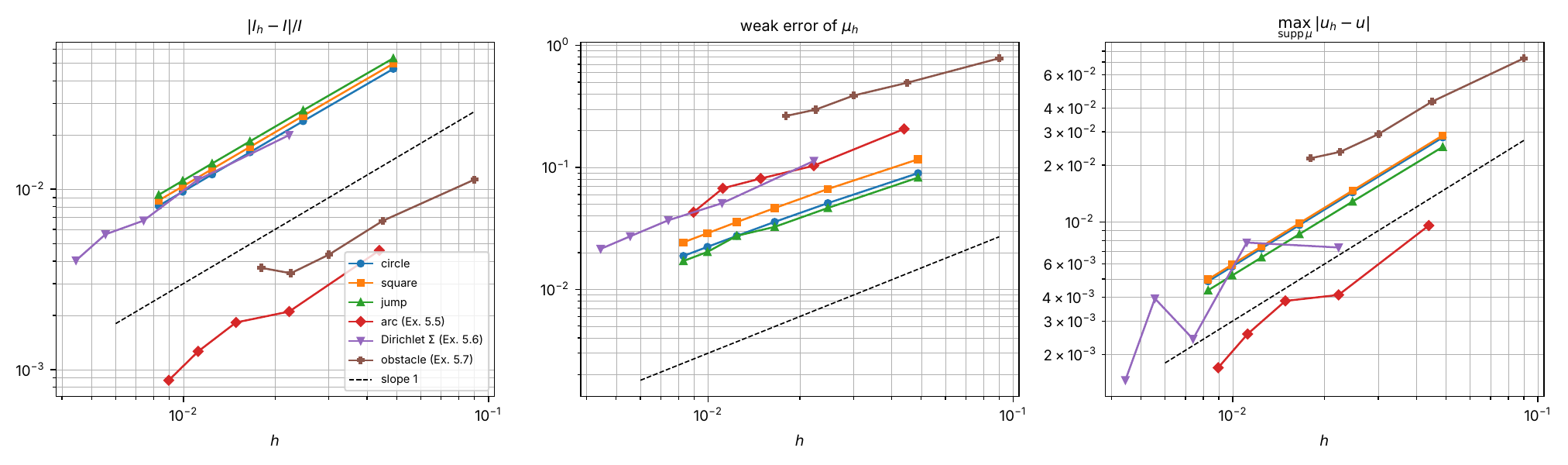}
\caption{Errors against the mesh size $h$ for the six test cases: relative cost error (left), coarse-grained error of the transport density (middle), uniform error of the potential on the transport set (right). The dashed line has slope one.}
\label{fig:convergence}
\end{figure}

Tables~\ref{tab:conv}--\ref{tab:bb} and Figure~\ref{fig:convergence} summarise the refinement study. Five observations stand out.
\begin{itemize}
\item \emph{Without obstacles, the cost converges at first order, monotonically and from below.} In the five cases without obstacle $I_h<I$, and the observed order is between $0.96$ and $1.07$. For the three single-sink tests on centred grids the product $N\,|I_h-I|/I$ is nearly constant, which makes first-order Richardson extrapolation very effective: the extrapolated costs are within $4$--$6\times10^{-5}$ of the exact values (Table~\ref{tab:orders}). For the arc and the Dirichlet example the error constant varies slightly with the grid (the position of $O$, $A$ and $B$ relative to the cell centres changes), and extrapolation gains less.
\item \emph{With an obstacle, the cost is approximated from above}, at order about $0.7$, because the staircase representation of the obstacle lengthens the discrete geodesics; the error is not monotone at the finest grids.
\item \emph{The transport density converges weakly}, at order $0.9$--$0.94$ except for the obstacle ($0.71$), including in all cases with one-dimensional parts. In the jump and obstacle examples the line densities are recovered to within a few per cent, while the bands that carry them shrink linearly with $h$.
\item \emph{The direction of $\nu$ is accurate}: the median error on the finest grid is $0.5^\circ$--$1.2^\circ$ without obstacle and $2.4^\circ$ with it. For the circle and the square this error levels off at about $1^\circ$ as $h$ decreases, which indicates that it is due to the anisotropy of the cell-centred averaging rather than to a lack of resolution.
\item \emph{The dual potential converges uniformly}: at first order for the single-sink tests and the arc, at order $0.77$ with the obstacle, and irregularly but down to $1.5\times10^{-3}$ in the Dirichlet case, where it converges with no normalisation at all, because $u_h=0$ on $\Sigma_h$ is built into \eqref{eq:P6h}. The duality gap stays at the level of the solver tolerance ($\le5\times10^{-8}$). The scheme thus delivers the full Monge--Kantorovich pair $(\mu,u)$ of Theorem~\ref{thm:BBS} and of \eqref{eq:MKSigma}.
\end{itemize}

\section{Discussion}\label{sec:discussion}
\paragraph{Why measures, and why Beckmann.} The examples of \cite{BBS97} were chosen to show that optimal conductors may contain lower-dimensional parts, which no formulation in terms of densities can represent. Formulation \eqref{eq:P7} accommodates such parts naturally, because its unknown is a vector measure and its cost is a total variation. The discretisation \eqref{eq:P7h} inherits this: the objective is a sum of cell norms, which is the total variation of a piecewise-constant measure, and the minimiser is free to concentrate its mass in a single row of cells. This is what happens on the jump ray in Figure~\ref{fig:jump}, and on the boundary of the obstacle and the tangent segments in Figure~\ref{fig:obstacle}. Approaches that regularise the problem, for instance the $p$-Laplacian approximation of \cite{BBDP} or entropic regularisation \cite{PeyreCuturi}, spread such concentrations over a width that depends on the regularisation parameter. A convex but unregularised formulation avoids this, at the price of solving a non-smooth problem.

\paragraph{Origin of the first-order error.} The data in our examples are as singular as the theory allows: point sinks, and curves that carry mass. The exact density has an integrable $1/r$ singularity at each sink, and it jumps across $\Gamma$. The discrete problem replaces each sink by a cell and each curve by a band of cells of width $O(h)$. Mass that, in the continuum, travels all the way to the sink can stop anywhere in the sink's cell, so each unit of mass travels on average about $O(h)$ less. This explains both the sign ($I_h<I$) and the first-order rate of the cost error in Tables~\ref{tab:conv} and~\ref{tab:bb}. With an obstacle, a second $O(h)$ effect of opposite sign appears: the staircase obstacle is larger than the true one, so discrete geodesics are longer, and this effect dominates in Example~5.7. 
Higher accuracy is therefore more likely to come from a better treatment of the singular data than from higher-order flux discretizations.
 Possible improvements include subtracting the known singular behavior near sinks, applying local mesh refinement around the sinks and $\Gamma$, or using Richardson extrapolation, whose reliability is supported by the observed monotone first-order convergence.
 
\paragraph{Anisotropy.} The cell-centred averaging in \eqref{eq:P7h} couples the $x_1$- and $x_2$-fluxes only through face averages. Near a sink, where all directions meet in a few cells, this produces a slight preference for the grid axes and diagonals: the core of $\mu_h$ near the sink is square rather than round (Figure~\ref{fig:circle-square}), and the direction error saturates at about $1^\circ$. The effect is local: it does not spoil the convergence of the cost, the potential or the coarse-grained density. A rotation-invariant discretisation of the flux, for example with Raviart--Thomas finite elements on unstructured meshes aligned with the data, should reduce it.

\paragraph{Obstacles and Dirichlet regions.} Both extensions of \cite{BouchitteButtazzo} cost nothing in the convex formulation: an obstacle removes cells and faces, and a Dirichlet region removes constraints. The dual problem adjusts automatically. The discrete Lipschitz condition is imposed only across faces inside $\Omega$, so that $u_h$ approximates a geodesic distance, and $u_h=0$ on $\Sigma_h$ comes from the missing constraints. The main limitation is geometric. A curved obstacle represented by whole cells introduces an $O(h)$ error that is not monotone in $h$; this is what limits the accuracy in Example~5.7 and prevents extrapolation. Cut cells, or a boundary-fitted unstructured mesh with a Raviart--Thomas discretisation of the flux, would remove it. Similarly, $\Sigma_h$ lies half a cell inside $\Omega$, which is another first-order effect that a face-based treatment of the Dirichlet condition would avoid. In the Dirichlet example the edges of the three families of segments, across which the exact density jumps, are smeared over a few cells. Since these edges are made of transport rays, an adaptive strategy would capture them sharply: compute a coarse solution, extract the rays from $u_h$, and refine along them.

\paragraph{The value of $x_0$ in Example~5.6.} The certificate of Section~\ref{sec:dirichlet} rests on a numerical check of the Lipschitz condition. It is supported by two independent computations, a point-to-point linear program and the Beckmann scheme, which agree with \eqref{eq:x0} to three or four digits. We think this is a good illustration of the value of a convex solver with a dual certificate for checking explicit constructions in optimal design. We emphasise that the structure of the optimal plan given in \cite{BouchitteButtazzo} is confirmed; only the value of the transition height differs.

\paragraph{Uniqueness.} Problem \eqref{eq:P7} is not unique in general. For the setting of Proposition~\ref{prop:exact}, however, $\lambda$-almost every point is transported to its unique nearest sink, yielding a unique optimal transport plan.
 By the transport-ray decomposition of optimal flows \cite[Ch.~4]{Santambrogio}, the corresponding measure $\nu$ is therefore also unique, consistent with the observed convergence of the computed fluxes to the exact solution. For data whose positive and negative parts touch or overlap, uniqueness of $\nu$ can fail; we observed this for smooth data in \cite{NdiayeSeck}. An interior-point method then returns one particular solution, roughly the analytic centre of the optimal face, and the comparison with an exact solution must be made through quantities that are unique, such as $I(f)$ or $u$ on the transport set.

\paragraph{Cost and scalability.} The interior-point solves take less than a minute for $N=241$ on one core, which is ample for two-dimensional studies. Their cost grows faster than the number of unknowns, however, so for three-dimensional problems or much finer grids, first-order splitting methods applied to the same discrete problem \eqref{eq:P7h} are the natural choice \cite{LiOsherGangbo,JacobsLeger,BenamouCarlier}. These methods preserve the convex structure and hence the ability to represent singular measures.

\paragraph{Extensions.} Two further extensions follow the programme of \cite{BBS97,BouchitteButtazzo}. The first is the vector-valued (elasticity) case of \cite[\S3]{BouchitteButtazzo}, in which $\nu$ becomes a symmetric-matrix-valued measure, the divergence acts row-wise, and the Euclidean norm is replaced by the norm dual to the elastic strain constraint; the discrete problem remains a second-order cone (or semidefinite) program. Example~5.1 of \cite{BouchitteButtazzo}, whose optimal measure is not known in closed form, would be a natural test. The second is the three-dimensional case, in which the optimal measures can have two-, one- and zero-dimensional parts.

\section{Conclusion}\label{sec:conclusion}
We have solved numerically the dual Monge--Kantorovich problem of Bouchitt\'e, Buttazzo and Seppecher for singular data, including design regions with obstacles and Dirichlet regions. The discretisation is the Beckmann problem on a staggered grid, written as a second-order cone program in mass-flux variables. Its conic dual is a discrete Kantorovich problem whose multipliers give the potential, vanishing on the Dirichlet region and Lipschitz with respect to a discrete geodesic distance. For curve-to-points data we proved a closed-form solution, which contains the examples of \cite{BBS97}. We validated the scheme on six examples with known solutions, three of which are the scalar examples of \cite{BouchitteButtazzo}.
\begin{itemize}
\item The discrete cost converges at first order, from below without obstacles; in the single-sink tests Richardson extrapolation brings it to within $6\times10^{-5}$ of the exact value.
\item The transport density converges weakly, and its one-dimensional parts --- on a jump ray, on the boundary of an obstacle, and on the tangent segments leaving it --- are captured with the correct line density.
\item The potential converges uniformly.
\end{itemize}
In the Dirichlet example the computations show that the optimal transition height is $x_0^*=0.3992$, the root of \eqref{eq:x0}, and not the published $0.2431$; a dual certificate and an independent linear program confirm this. Through Theorem~\ref{thm:BBS}, the computations give directly the optimal conductivity, the optimal temperature and the optimal energy of the mass optimization problem. The main limitations are the first-order accuracy, which is due to point sinks and to the staircase representation of curved obstacles, and a mild grid anisotropy. Both can be addressed by local refinement or by boundary-fitted meshes.


\end{document}